\documentclass[12pt,a4paper,reqno]{amsart}
\usepackage[utf8]{inputenc}
\usepackage[T1]{fontenc}
\usepackage{lmodern}
\usepackage{amsmath,amssymb,amsthm,mathtools}
\usepackage{enumitem}
\usepackage{microtype}
\usepackage{geometry}
\usepackage{hyperref}
\usepackage{tikz}
\usetikzlibrary{positioning,arrows.meta}
\hypersetup{colorlinks=true,linkcolor=blue,citecolor=blue,urlcolor=blue}
\numberwithin{equation}{section}
\newtheorem{theorem}{Theorem}[section]
\newtheorem{proposition}[theorem]{Proposition}

\newtheorem{corollary}[theorem]{Corollary}
\theoremstyle{definition}
\newtheorem{definition}[theorem]{Definition}
\newtheorem{example}[theorem]{Example}
\theoremstyle{remark}

\newcommand{\Ann}{\operatorname{Ann}}
\newcommand{\End}{\operatorname{End}}
\newcommand{\Hom}{\operatorname{Hom}}
\newcommand{\Ker}{\operatorname{Ker}}
\renewcommand{\Im}{\operatorname{Im}}

\newcommand{\Frac}{\operatorname{Frac}}

\title[Kernel Multiplication Modules]{Kernel Multiplication Modules}
\author{Violeta Leoreanu-Fotea}
\address{Faculty of Mathematics, Alexandru Ioan Cuza University,
Ia\c{s}i, Romania}
\email{foteavioleta@gmail.com}
\author{Amor Hasi\'{c}}
\thanks{Corresponding author: Amor Hasi\'{c}, \texttt{amorhasic@gmail.com}.}
\address{Department of Computer Science, University of Novi Pazar,
Novi Pazar, Serbia}
\email{amorhasic@gmail.com}
\date{}

\DeclareMathOperator{\Soc}{Soc}
\DeclareMathOperator{\Supp}{Supp}
\begin{document}
\begin{abstract}
We study kernel multiplication modules (KM-modules),
in which every endomorphism kernel is an ideal multiple
of the module. We characterize arbitrary direct sums
of KM-modules and show that the endomorphism ring
of every KM-module is semicommutative. For finitely presented modules,
we establish a local-global criterion.
Faithful finitely generated KM-modules over integral
domains are precisely the torsion-free modules of rank one. Over reduced Noetherian rings, we characterize
faithful finitely generated KM-modules in terms
of ideals containing regular elements and idempotents of the total
ring of fractions.
We characterize Pr\"ufer and Dedekind domains in terms
of KM-modules and establish the equivalence between
the KM and multiplication properties for finitely
presented modules over Pr\"ufer domains.
We prove that a finite-length module is KM if and
only if it is cyclic, and characterize finite-length
modules that are both KM and Rickart.
Finally, we investigate hereditary KM-modules
and closure properties.
\end{abstract} 
\maketitle
\section{Introduction}
The kernels of module endomorphisms provide useful information about module structure. Multiplication modules, introduced and studied in \cite{Barnard,ElBastSmith,Tuganbaev}, are characterized by the requirement that every submodule be an ideal multiple of the module. Rickart modules, on the other hand, require every endomorphism kernel to be a direct summand \cite{LeeRickart,LeeRizviRoman}. Related developments include dual Rickart modules \cite{LeeDualRickart}, finite $\Sigma$-Rickart modules \cite{LeeMedina}, and further variants \cite{Crivei,MedinaRincon,Asgari,Sabti,Maleki}. Recent studies of multiplication modules include \cite{Boudine,Bavula,Ballal}.

Motivated by these two approaches, we study modules whose endomorphism kernels are ideal multiples of the module. We call them kernel multiplication modules, or KM-modules. Every multiplication module is KM, but the converse fails even for finitely generated modules over Noetherian domains. The KM and Rickart properties are independent.

Related terminology occurs in the study of split kernel multiplication modules by Leoreanu-Fotea, Tekir and Erdemir \cite{LTE}. In that setting, every submodule $N$ admits a decomposition $N=IM\oplus\Ker f$, while the idempotent variant requires $N=I\Im f\oplus\Ker f$ with $f^2=f$. In contrast, the KM condition concerns every endomorphism kernel itself, requiring $\Ker f=IM$. Thus the two approaches address different structural questions.

The KM condition combines the ideal-multiple requirement of multiplication modules with the restriction to endomorphism kernels used in Rickart theory. Full invariance of these kernels yields semicommutativity and centrality of idempotents by standard endomorphism-ring arguments. Our main structural contributions concern the additional restrictions imposed by ideal generation: the annihilator criterion for arbitrary direct sums (Theorem~\ref{thm:infinite-sum}), the rank-one description over domains (Theorem~\ref{thm:faithful-domain}), the idempotent criterion over reduced Noetherian rings (Theorem~\ref{thm:reduced_characterization}), and the cyclicity criterion for finite-length modules (Theorem~\ref{thm:finite-length}). The localization arguments use standard finite-presentation and colon identities, while the classifications combine these identities with the structure of modules over the relevant rings.

We first establish basic properties and restrictions on direct decompositions. In particular, we prove that the endomorphism ring of a KM-module is semicommutative and characterize arbitrary direct sums of KM-modules. We then establish a local-global criterion for
finitely presented modules and obtain structural
characterizations over integral domains, Pr\"ufer
domains, reduced Noetherian rings and Artinian rings. The final sections investigate finite-length modules, hereditary KM-modules and closure properties.

Throughout, $R$ denotes a commutative ring with identity and all modules are unital. The zero module is regarded as cyclic. For an $R$-module $M$, we denote its endomorphism ring by $\End_R(M)$, its annihilator by $\Ann_R(M)$ and its socle by $\Soc(M)$. For $N\leq M$, put $(N:_R M)=\{r\in R:rM\subseteq N\}$.
\section{Kernel Multiplication Modules: Basic Properties}

\begin{definition}
An $R$-module $M$ is called a \emph{kernel multiplication
module}, or briefly a KM-module, if for every
$f\in\End_R(M)$ there exists an ideal $I$ of $R$
such that $\Ker f=IM$.
\end{definition}

\begin{proposition}\label{prop:colon}
An $R$-module $M$ is KM if and only if
$\Ker f=(\Ker f:_R M)M$ for every $f\in\End_R(M)$.
\end{proposition}

\begin{proof}
Suppose that $M$ is KM and let $\Ker f=IM$.
Since $I\subseteq(\Ker f:_R M)$, we obtain
$IM\subseteq(\Ker f:_R M)M\subseteq\Ker f$.
For the converse, take $I=(\Ker f:_R M)$.
\end{proof}

\begin{corollary}\label{cor:annimage}
An $R$-module $M$ is KM if and only if
$\Ker f=\Ann_R(\Im f)M$ for every $f\in\End_R(M)$.
\end{corollary}

\begin{proof}
For every $f\in\End_R(M)$, we have
$(\Ker f:_R M)=\Ann_R(\Im f)$.
Apply Proposition~\ref{prop:colon}.
\end{proof}

\begin{proposition}\label{prop:mult}
Every multiplication module is KM.
In particular, every cyclic module is KM.
\end{proposition}

\begin{proof}
The assertion follows directly from the definitions
and the fact that every cyclic module is a
multiplication module.
\end{proof}

\begin{proposition}\label{prop:fully_kernel}
Every endomorphism kernel of a KM-module is
fully invariant.
\end{proposition}

\begin{proof}
Let $f,g\in\End_R(M)$ and write $\Ker f=IM$.
Then $g(\Ker f)=Ig(M)\subseteq IM=\Ker f$.
\end{proof}

\begin{proposition}\label{prop:summand}
Every direct summand of a KM-module is KM.
\end{proposition}

\begin{proof}
Let $M=A\oplus B$ be KM and $f\in\End_R(A)$.
Since $\Ker(f\oplus 1_B)=IM$ for some ideal $I$,
we obtain $\Ker f\oplus 0=IA\oplus IB$.
Thus $\Ker f=IA$.
\end{proof}

\begin{corollary}
If $M$ is KM and $A$ is a direct summand of $M$,
then $M/A$ is KM.
\end{corollary}

\begin{proof}
Apply Proposition~\ref{prop:summand} to a direct complement
of $A$ in $M$.
\end{proof}


\section{Direct Decompositions and Endomorphism Rings}
\begin{theorem}\label{thm:semicommutative}
The endomorphism ring of a KM-module is semicommutative, that is, $fg=0$ implies $fhg=0$ for every endomorphism $h$.
\end{theorem}
\begin{proof}
If $fg=0$, then $\Im g\subseteq\Ker f$. By Proposition~\ref{prop:fully_kernel}, $h(\Im g)\subseteq\Ker f$, so $fhg=0$.
\end{proof}
\begin{corollary}
The right annihilator of every subset of the endomorphism ring of a KM-module is a two-sided ideal.
\end{corollary}
\begin{theorem}\label{thm:fully}
If $M=A\oplus B$ is KM, then both summands are fully invariant and $\Hom_R(A,B)=0=\Hom_R(B,A)$.
\end{theorem}
\begin{proof}
Both summands are kernels of projections, so they are fully invariant by Proposition~\ref{prop:fully_kernel}. For $u:A\to B$, the map $(a,b)\mapsto(0,u(a))$ is an endomorphism of $M$. Full invariance of $A$ forces $u(A)\subseteq A\cap B=0$. The other direction is symmetric.
\end{proof}
\begin{corollary}\label{cor:idempotents}
Every idempotent in the endomorphism ring of a KM-module is central.
\end{corollary}
\begin{proof}
For an idempotent $e$, both summands of $M=\Im e\oplus\Ker e$ are fully invariant by Theorem~\ref{thm:fully}. Hence every endomorphism commutes with $e$.
\end{proof}
\begin{theorem}\label{thm:comaximal_necessary}
Let $M=A\oplus B$ be KM. If $A$ is finitely generated, then $\Ann_R(A)+\Ann_R(B)=R$.
\end{theorem}
\begin{proof}
Write $A=IM$ for an ideal $I$, since $A$ is a projection kernel. Then $A=IA$ and $IB=0$. If $A=0$, the conclusion is immediate. Otherwise, choose generators $a_1,\ldots,a_n$ of $A$ and write $a_i=\sum_j c_{ij}a_j$ with $c_{ij}\in I$. For $C=(c_{ij})$, the column of generators is annihilated by $1_n-C$. The identity $\operatorname{adj}(1_n-C)(1_n-C)=\det(1_n-C)1_n$ shows that $\det(1_n-C)$ annihilates $A$. This determinant has the form $1-a$ with $a\in I$. Thus $1-a\in\Ann_R(A)$ and, since $IB=0$, $a\in\Ann_R(B)$. Their sum is $1$.
\end{proof}
\begin{corollary}\label{thm:localindecomp}
Every nonzero finitely generated KM-module over a local ring is indecomposable.
\end{corollary}
\begin{proof}
Two proper ideals of a local ring cannot be comaximal. Apply Theorem~\ref{thm:comaximal_necessary}.
\end{proof}
\begin{corollary}\label{cor:disjoint_support}
If $M=A\oplus B$ is a finitely generated KM-module, then $\Supp_R(A)\cap\Supp_R(B)=\varnothing$.
\end{corollary}
\begin{proof}
Use Theorem~\ref{thm:comaximal_necessary} and the equality $\Supp_R(N)=V(\Ann_R(N))$ for finitely generated modules $N$.
\end{proof}
\begin{corollary}\label{cor:faithful_connected}
Over a ring with no nontrivial idempotents, every nonzero faithful finitely generated KM-module is indecomposable.
\end{corollary}
\begin{proof}
If $M=A\oplus B$ with both summands nonzero, their annihilators are comaximal by Theorem~\ref{thm:comaximal_necessary} and have zero intersection by faithfulness. The Chinese remainder theorem yields a nontrivial product decomposition of $R$, a contradiction.
\end{proof}

\section{Relations with Rickart and Multiplication Modules}

Recall that an $R$-module $M$ is Rickart if $\Ker f$
is a direct summand of $M$ for every $f\in\End_R(M)$.

\begin{theorem}\label{thm:KM-Rickart}
Let $M\ne 0$ be an indecomposable $R$-module.
The following statements are equivalent:
\begin{enumerate}[label=(\roman*)]
\item $M$ is Rickart;
\item $M$ is KM and Rickart;
\item every nonzero endomorphism of $M$ is injective.
\end{enumerate}
\end{theorem}

\begin{proof}
$(i)\Rightarrow(iii)$ Since $M$ is Rickart and indecomposable,
the kernel of every endomorphism is either $0$ or $M$.
Thus every nonzero endomorphism is injective.

$(iii)\Rightarrow(ii)$ Every endomorphism kernel is
either $0=0M$ or $M=RM$, both direct summands of $M$.

$(ii)\Rightarrow(i)$ Immediate.
\end{proof}

\begin{corollary}\label{cor:local-rickart}
Let $R$ be a local ring and $M\ne 0$ a finitely
generated $R$-module. Then $M$ is KM and Rickart
if and only if every nonzero endomorphism of $M$
is injective.
\end{corollary}

\begin{proof}
The forward implication follows from Corollary~\ref{thm:localindecomp} and Theorem~\ref{thm:KM-Rickart}. Conversely, if every nonzero endomorphism is injective, every kernel is $0$ or $M$, so both properties hold.
\end{proof}

\begin{example}\label{ex:Q}
The $\mathbb Z$-module $\mathbb Q$ is KM and Rickart,
since every nonzero endomorphism is injective.
However, it is not a multiplication module, since
its only ideal multiples are $0$ and $\mathbb Q$,
whereas $\mathbb Z$ is a nonzero proper submodule.
\end{example}

\begin{example}\label{ex:Z4}
The module $\mathbb Z/4\mathbb Z$ is KM, being cyclic,
but it is not Rickart, since the kernel of multiplication
by $2$ is not a direct summand.
\end{example}

\begin{example}\label{ex:Z2}
The $\mathbb Z$-module $\mathbb Z^2$ is Rickart,
since every endomorphism image is free and hence
projective. However, it is not KM, since the kernel
$0\oplus\mathbb Z$ of the first projection is not
an ideal multiple of $\mathbb Z^2$.
\end{example}

The preceding examples show that the KM and Rickart
properties are independent and that the class of
multiplication modules is properly contained in
the class of KM-modules.

\begin{proposition}\label{prop:rankone}
Every nonzero torsion-free module of rank one over
an integral domain is KM and Rickart.
\end{proposition}

\begin{proof}
Let $K=\operatorname{Frac}(R)$ and
$0\ne f\in\End_R(M)$. Since $M$ is torsion-free,
the induced endomorphism $1_K\otimes f$ of the
one-dimensional $K$-vector space $K\otimes_R M$
is nonzero, hence injective. Consequently, $f$
is injective, and the assertion follows.
\end{proof}

\begin{corollary}
Every nonzero ideal of an integral domain is
KM and Rickart.
\end{corollary}

\begin{example}\label{ex:fg_nonmult}
Let $R=k[X,Y]$ and $M=(X,Y)$, where $k$ is a field.
By Proposition~\ref{prop:rankone}, $M$ is KM and Rickart.

However, $M$ is not a multiplication module.
Indeed, if $(X)=IM$ for some ideal $I$ of $R$,
then $IY\subseteq(X)$, so $I\subseteq(X)$.
Consequently, $IM\subseteq(X^2,XY)$, contradicting
$X\in IM$.
\end{example}

\begin{example}
Let $R=\mathbb Z\times\mathbb Z$ and
$M=\mathbb Q\oplus\mathbb Z/4\mathbb Z$, with the
componentwise $R$-module structure.
Since both components are KM-modules and
their annihilators are comaximal, $M$ is KM by Corollary~\ref{thm:finite-sum}.
However, $M$ is neither a multiplication
module nor a Rickart module, since
$\mathbb Q$ is not a multiplication module
and $\mathbb Z/4\mathbb Z$ is not Rickart.
\end{example}

The $\mathbb Z$-module $\mathbb Z/4\mathbb Z\oplus\mathbb Z/4\mathbb Z$ is not KM by Corollary~\ref{cor:fg-sum}, and it is not Rickart since its direct summand $\mathbb Z/4\mathbb Z$ is not Rickart. Hence it is not a multiplication module either.

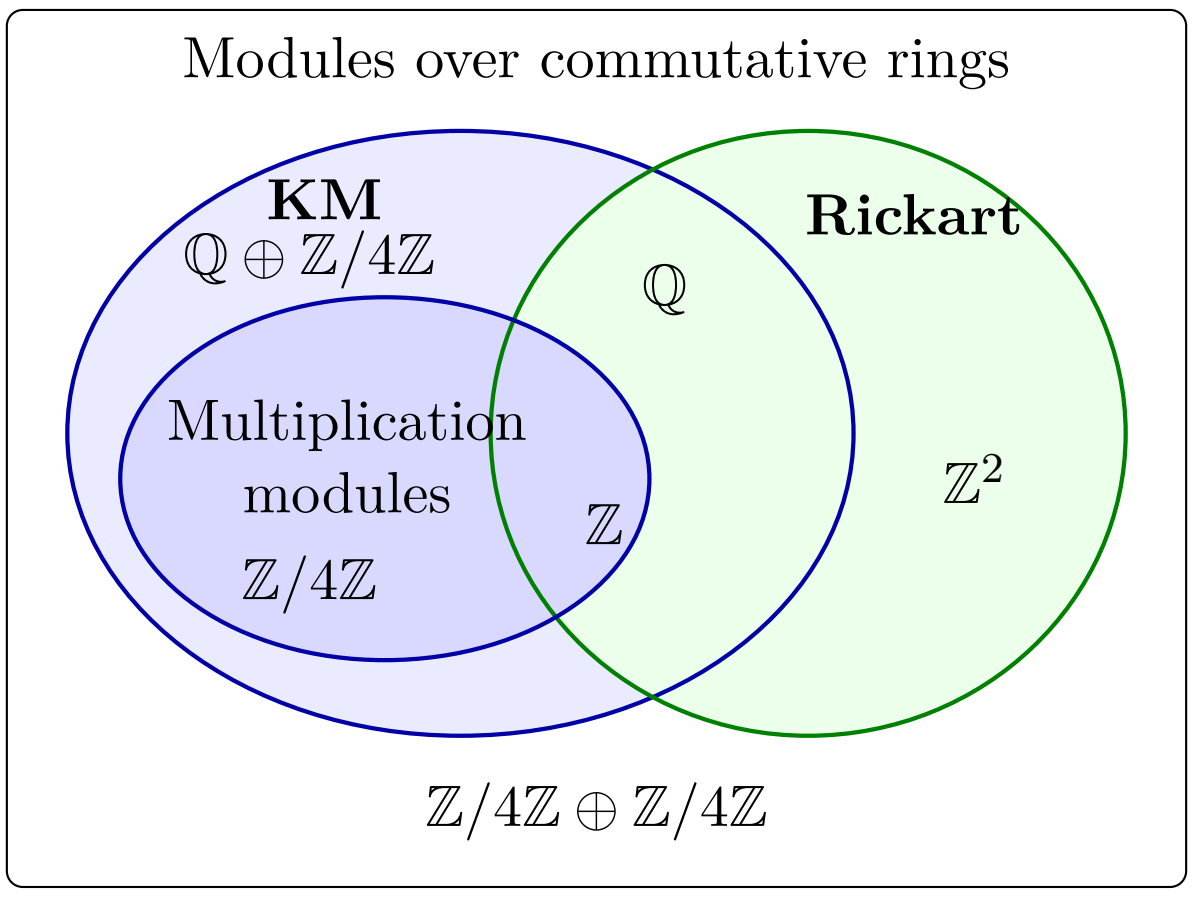
\begin{figure}[htbp]
\centering
\begin{tikzpicture}[
    every node/.style={font=\small}]

\draw[rounded corners=3pt]
    (-3.9,-3) rectangle (3.9,2.8);
\node at (0,2.45)
    {Modules over commutative rings};

\fill[blue!8] (-0.9,0)
    ellipse (2.6cm and 2cm);

\fill[green!8] (1.4,0)
    ellipse (2.1cm and 2cm);

\fill[blue!15] (-1.4,-0.3)
    ellipse (1.75cm and 1.2cm);

\draw[blue!65!black,thick] (-0.9,0)
    ellipse (2.6cm and 2cm);
\draw[green!50!black,thick] (1.4,0)
    ellipse (2.1cm and 2cm);
\draw[blue!65!black,thick] (-1.4,-0.3)
    ellipse (1.75cm and 1.2cm);

\node at (-1.8,1.55) {\textbf{KM}};
\node at (2.1,1.45) {\textbf{Rickart}};
\node[align=center] at (-1.65,-0.15)
    {Multiplication\\ modules};

\node at (-1.9,-1.0) {$\mathbb Z/4\mathbb Z$};
\node at (0.05,-0.6) {$\mathbb Z$};
\node at (0.45,0.95) {$\mathbb Q$};
\node at (2.5,-0.3) {$\mathbb Z^2$};
\node at (-1.9,1.15)
    {$\mathbb Q\oplus\mathbb Z/4\mathbb Z$};
\node at (0,-2.5)
    {$\mathbb Z/4\mathbb Z\oplus\mathbb Z/4\mathbb Z$};

\end{tikzpicture}
\caption{Relationships between multiplication,
KM and Rickart modules. All examples are
$\mathbb Z$-modules, except
$\mathbb Q\oplus\mathbb Z/4\mathbb Z$, which is considered
as a $(\mathbb Z\times\mathbb Z)$-module.}
\label{fig:KM-Rickart}
\end{figure}

The relationships between multiplication,
KM and Rickart modules are illustrated in
Figure~\ref{fig:KM-Rickart}.

\newpage 

\section{Direct Sums of KM-Modules}
We use the convention that an empty intersection of ideals is $R$.
\begin{theorem}\label{thm:infinite-sum}
Let $M=\bigoplus_{\lambda\in\Lambda}M_\lambda$ and put $A_\lambda=\bigcap_{\mu\ne\lambda}\Ann_R(M_\mu)$. Then $M$ is KM if and only if every $M_\lambda$ is KM and $A_\lambda M_\lambda=M_\lambda$ for all $\lambda\in\Lambda$.
\end{theorem}
\begin{proof}
Suppose $M$ is KM. Each summand is KM by Proposition~\ref{prop:summand}. Since $M_\lambda$ is the kernel of the projection onto the sum of the other components, $M_\lambda=J_\lambda M$ for some ideal $J_\lambda$. Thus $J_\lambda M_\mu=0$ for $\mu\ne\lambda$ and $J_\lambda M_\lambda=M_\lambda$. Hence $J_\lambda\subseteq A_\lambda$ and $A_\lambda M_\lambda=M_\lambda$.

Conversely, let $f\in\End_R(M)$. Since $A_\lambda M_\lambda=M_\lambda$, we have $f(M_\lambda)=f(A_\lambda M_\lambda)=A_\lambda f(M_\lambda)\subseteq A_\lambda M=M_\lambda$. Every element of $M$ has finite support, so $f=\bigoplus_\lambda f_\lambda$, where $f_\lambda=f|_{M_\lambda}$. Choose ideals $I_\lambda$ with $\Ker f_\lambda=I_\lambda M_\lambda$ and put $I=\sum_\lambda I_\lambda A_\lambda$, the algebraic sum of ideals (each element is a finite sum). For $\mu\ne\lambda$, $A_\mu M_\lambda=0$. Consequently, $IM_\lambda=I_\lambda A_\lambda M_\lambda=I_\lambda M_\lambda$. Taking direct sums gives $\Ker f=\bigoplus_\lambda I_\lambda M_\lambda=IM$.
\end{proof}
\begin{corollary}\label{thm:finite-sum}
Let $M_1,\ldots,M_n$ have pairwise comaximal annihilators. Then $\bigoplus_{i=1}^n M_i$ is KM if and only if every $M_i$ is KM.
\end{corollary}
\begin{proof}
Pairwise comaximality gives $A_i+\Ann_R(M_i)=R$, where $A_i=\bigcap_{j\ne i}\Ann_R(M_j)$. Hence $A_iM_i=M_i$. Apply Theorem~\ref{thm:infinite-sum}.
\end{proof}
\begin{corollary}\label{cor:fg-sum}
Let $M_1,\ldots,M_n$ be finitely generated. Then $\bigoplus_{i=1}^n M_i$ is KM if and only if each $M_i$ is KM and their annihilators are pairwise comaximal.
\end{corollary}
\begin{proof}
Necessity follows from Proposition~\ref{prop:summand} and Theorem~\ref{thm:comaximal_necessary}, applied to $M_i\oplus\bigoplus_{j\ne i}M_j$ for each $i$. Sufficiency follows from Corollary~\ref{thm:finite-sum}.
\end{proof}
\begin{corollary}\label{cor:semisimple}
Let $M=\bigoplus_{\lambda\in\Lambda}R/\mathfrak m_\lambda$, where each $\mathfrak m_\lambda$ is maximal. Then $M$ is KM if and only if $\mathfrak m_\lambda+\bigcap_{\mu\ne\lambda}\mathfrak m_\mu=R$ for every $\lambda$.
\end{corollary}
\begin{proof}
Apply Theorem~\ref{thm:infinite-sum} to the cyclic summands.
\end{proof}
\begin{corollary}\label{thm:semisimple}
A finitely generated semisimple module is KM if and only if its simple summands are pairwise nonisomorphic.
\end{corollary}
\begin{proof}
Apply Corollary~\ref{cor:fg-sum}, since simple modules over $R$ are determined by their maximal annihilators.
\end{proof}
\begin{corollary}\label{thm:field}
A vector space $V$ over a field $k$ is KM if and only if $\dim_k V\leq1$.
\end{corollary}
\begin{proof}
Apply Corollary~\ref{cor:semisimple} to a decomposition into one-dimensional spaces.
\end{proof}
\begin{example}
The module $\bigoplus_{p\text{ prime}}\mathbb Z/p\mathbb Z$ is not KM, although its summands have pairwise comaximal annihilators. Indeed, $\bigcap_{q\ne p}q\mathbb Z=0$, where $q$ ranges over primes. Apply Corollary~\ref{cor:semisimple}.
\end{example}
\begin{theorem}\label{thm:fg-KM-Rickart}
A nonzero finitely generated module $M$ over a Noetherian ring is KM and Rickart if and only if $M=\bigoplus_{i=1}^n M_i$, where every nonzero endomorphism of each $M_i$ is injective and their annihilators are pairwise comaximal.
\end{theorem}
\begin{proof}
If $M$ is KM and Rickart, it has a finite decomposition into indecomposable modules: otherwise one could repeatedly split a summand admitting no finite indecomposable decomposition, producing a strictly ascending chain of partial direct sums of nonzero summands. Each summand is KM and Rickart (extend its endomorphisms by the identity on the complement). Apply Theorem~\ref{thm:KM-Rickart} and Corollary~\ref{cor:fg-sum}. Conversely, each summand is KM and Rickart. By Corollary~\ref{thm:finite-sum}, $M$ is KM. Every endomorphism preserves each summand by Theorem~\ref{thm:fully}, applied to that summand and its complement, so its kernel is a direct sum of direct summands and hence splits.
\end{proof}
\section{Localization and Local Characterizations}

\begin{theorem}\label{thm:localization}
Let $M$ be a finitely presented KM-module and
$S$ a multiplicatively closed subset of $R$.
Then $S^{-1}M$ is a KM-module over $S^{-1}R$.
\end{theorem}

\begin{proof}
Since $M$ is finitely presented, we have
$S^{-1}\End_R(M)\cong
\End_{S^{-1}R}(S^{-1}M)$.
Thus every endomorphism $g$ of $S^{-1}M$ has
the form $g=s^{-1}f_S$, where $f\in\End_R(M)$
and $s\in S$.

Since $s$ is a unit in $S^{-1}R$, $\Ker g=\Ker f_S$. Since $M$ is KM, there exists an ideal $I$
such that $\Ker f=IM$. By exactness of localization,
\[
\Ker g=S^{-1}\Ker f
=(S^{-1}I)(S^{-1}M).
\]
Hence $S^{-1}M$ is KM.
\end{proof}

For later use, recall the following localization identity. If $M$ is finitely generated, $N\leq M$ and $S$ is multiplicatively closed, then
\[
S^{-1}(N:_R M)=(S^{-1}N:_{S^{-1}R}S^{-1}M).
\]
One inclusion is immediate. For the other, let $r/s$ belong to the right-hand side and choose generators $m_1,\ldots,m_n$ of $M$. For each $i$, there exists $t_i\in S$ with $t_i r m_i\in N$. Then $t=\prod_i t_i$ satisfies $trM\subseteq N$, so $r/s=tr/(ts)$ belongs to the left-hand side.

\begin{theorem}\label{thm:local-global}
Let $M$ be a finitely generated $R$-module.
If $M_{\mathfrak m}$ is KM over $R_{\mathfrak m}$
for every maximal ideal $\mathfrak m$ of $R$,
then $M$ is KM.
\end{theorem}

\begin{proof}
Let $f\in\End_R(M)$ and put $N=\Ker f$ and
$I=(N:_R M)$.
Since $M$ is finitely generated, for every
maximal ideal $\mathfrak m$ we have
\[
I_{\mathfrak m}
=(N_{\mathfrak m}:_{R_{\mathfrak m}}M_{\mathfrak m}).
\]
Moreover, $N_{\mathfrak m}=\Ker f_{\mathfrak m}$.
By Proposition~\ref{prop:colon},
$N_{\mathfrak m}=I_{\mathfrak m}M_{\mathfrak m}
=(IM)_{\mathfrak m}$.
Equality of submodules can be tested at all maximal ideals (apply localization to $N/IM$). Thus $N=IM$, and hence $M$ is KM.
\end{proof}

\begin{corollary}\label{cor:local-global}
Let $M$ be a finitely presented $R$-module.
Then $M$ is KM if and only if $M_{\mathfrak m}$
is KM for every maximal ideal $\mathfrak m$ of $R$.
\end{corollary}

\begin{proof}
Apply Theorems~\ref{thm:localization} and~\ref{thm:local-global}.
\end{proof}

\begin{corollary}\label{cor:locally-indecomp}
Let $M$ be a finitely presented KM-module.
Then every nonzero localization $M_{\mathfrak m}$
at a maximal ideal $\mathfrak m$ is indecomposable.
\end{corollary}

\begin{proof}
Apply Theorem~\ref{thm:localization} and Corollary~\ref{thm:localindecomp}.
\end{proof}


\section{Kernel Multiplication Modules over Domains}
\subsection{Faithful modules}
\begin{theorem}\label{thm:faithful-domain}
Let $R$ be an integral domain and $M$ a faithful finitely generated $R$-module. The following are equivalent:
\begin{enumerate}[label=(\roman*)]
\item $M$ is KM;
\item $M$ is torsion-free of rank one;
\item $M$ is isomorphic to a nonzero ideal of $R$.
\end{enumerate}
\end{theorem}
\begin{proof}
$(i)\Rightarrow(ii)$ For $0\ne a\in R$, faithfulness gives $\Ann_R(aM)=0$. By Corollary~\ref{cor:annimage}, $(0:_M a)=0$, so $M$ is torsion-free. Put $K=\Frac(R)$. Since $M$ spans the nonzero vector space $K\otimes_R M$ over $K$, a nonzero linear functional restricts nontrivially to $M$. Clearing denominators on a finite generating set gives a nonzero map $\varphi:M\to R$. If the rank is at least two, the localized map has nonzero kernel, and exactness of localization gives $\Ker\varphi\ne0$. For $0\ne x\in M$, the map $R\to M$, $r\mapsto rx$, is injective by torsion-freeness. Hence $f(m)=\varphi(m)x$ has kernel $\Ker\varphi$ and nonzero torsion-free image. Thus $\Ann_R(\Im f)=0$, contradicting Corollary~\ref{cor:annimage}.

$(ii)\Rightarrow(iii)$ Embed $M$ in $K$ and clear denominators on a finite generating set.

$(iii)\Rightarrow(i)$ Apply Proposition~\ref{prop:rankone}.
\end{proof}
\begin{corollary}
Every finitely generated KM-module over a domain is either torsion or torsion-free of rank one.
\end{corollary}
\begin{proof}
A module that is not torsion is faithful, since a nonzero annihilator would make every element torsion. Apply Theorem~\ref{thm:faithful-domain}.
\end{proof}
\begin{corollary}
For a domain $R$ and $n\ge1$, $R^n$ is KM if and only if $n=1$.
\end{corollary}

\subsection{Principal ideal domains}

\begin{theorem}\label{thm:PID}
Let $R$ be a principal ideal domain and $M$
a finitely generated $R$-module.
Then $M$ is KM if and only if $M$ is cyclic.
\end{theorem}

\begin{proof}
Suppose that $M$ is KM. By the structure theorem,
$M$ is a finite direct sum of cyclic modules whose
annihilators are linearly ordered by inclusion.
By Corollary~\ref{cor:fg-sum}, the annihilators of distinct
nonzero summands must be comaximal.
Since two comparable proper ideals cannot be
comaximal, $M$ has at most one nonzero summand.
Thus $M$ is cyclic.

The converse follows from Proposition~\ref{prop:mult}.
\end{proof}
\subsection{Pr\"ufer and Dedekind domains}

\begin{theorem}\label{thm:prufer}
Let $R$ be a Pr\"ufer domain and $M$ a finitely
presented $R$-module. The following statements
are equivalent:
\begin{enumerate}[label=(\roman*)]
\item $M$ is KM;
\item $M$ is a multiplication module;
\item $M_{\mathfrak m}$ is cyclic for every
maximal ideal $\mathfrak m$ of $R$.
\end{enumerate}
\end{theorem}

\begin{proof}
$(i)\Rightarrow(iii)$ By Theorem~\ref{thm:localization},
$M_{\mathfrak m}$ is KM over the valuation domain
$R_{\mathfrak m}$. Every finitely presented module
over a valuation domain is a finite direct sum
of cyclic modules. Indeed, in a finite presentation matrix, a nonzero entry generating the largest principal ideal divides all entries. Moving it to the first diagonal position and clearing its row and column, then repeating on the remaining matrix, gives a diagonal presentation. If $M_{\mathfrak m}\ne0$, Corollary~\ref{thm:localindecomp} therefore gives cyclicity; the zero module is also cyclic.

$(iii)\Rightarrow(ii)$ Let $N$ be a submodule
of $M$ and put $I=(N:_R M)$.
Since $M$ is finitely generated, for every
maximal ideal $\mathfrak m$ we have
\[
I_{\mathfrak m}
=(N_{\mathfrak m}:_{R_{\mathfrak m}}M_{\mathfrak m}).
\]
Since $M_{\mathfrak m}$ is cyclic,
$N_{\mathfrak m}=I_{\mathfrak m}M_{\mathfrak m}$.
The local criterion for equality of submodules gives $N=IM$, so $M$ is a multiplication module.

$(ii)\Rightarrow(i)$ Apply Proposition~\ref{prop:mult}.
\end{proof}

\begin{corollary}\label{cor:dedekind}
Let $R$ be a Dedekind domain and $M$ a finitely
generated $R$-module. Then $M$ is KM if and only
if $M$ is a multiplication module.
\end{corollary}

\begin{proof}
Every Dedekind domain is a Noetherian Pr\"ufer
domain. Apply Theorem~\ref{thm:prufer}.
\end{proof}

\begin{theorem}\label{thm:char-prufer}
Let $R$ be an integral domain. The following
statements are equivalent:
\begin{enumerate}[label=(\roman*)]
\item $R$ is a Pr\"ufer domain;
\item every finitely generated KM ideal of $R$
is a multiplication module;
\item every nonzero two-generated ideal of $R$
is a multiplication module.
\end{enumerate}
\end{theorem}

\begin{proof}
$(i)\Rightarrow(ii)$ Every nonzero finitely
generated ideal of a Pr\"ufer domain is invertible,
hence a multiplication module.

$(ii)\Rightarrow(iii)$ Every nonzero ideal of $R$
is KM by Proposition~\ref{prop:rankone}.

$(iii)\Rightarrow(i)$ Let $I$ be a nonzero
two-generated ideal of $R$.
Since $I$ is a multiplication module, each localization $I_{\mathfrak m}$ is also multiplication: for $L\leq I_{\mathfrak m}$, its contraction $N=\{x\in I:x/1\in L\}$ satisfies $N_{\mathfrak m}=L$, and $N=JI$ for some ideal $J$ of $R$. Hence $L=J_{\mathfrak m}I_{\mathfrak m}$. A finitely generated multiplication module $L$ over a local ring $(A,\mathfrak n)$ is cyclic: if $L\ne0$, Nakayama's lemma gives $x\in L\setminus\mathfrak nL$. Writing $Ax=JL$ forces $J=A$, since otherwise $x\in\mathfrak nL$. Thus $I_{\mathfrak m}$ is cyclic.
Thus $I$ is locally principal and hence invertible.
Consequently, $R$ is a Pr\"ufer domain.
\end{proof}

\begin{corollary}
Let $R$ be a Noetherian domain which is not a field.
Then $R$ is a Dedekind domain if and only if
every finitely generated KM-module is a
multiplication module.
\end{corollary}

\begin{proof}
The forward implication follows from Corollary 
\ref{cor:dedekind}.
Conversely, by Theorem~\ref{thm:char-prufer},
$R$ is a Pr\"ufer domain.
Since $R$ is Noetherian and is not a field,
it is a Dedekind domain.
\end{proof}


\section{Kernel Multiplication Modules over
Reduced Noetherian Rings}

Throughout this section, $R$ denotes a reduced Noetherian
ring, $S$ the set of regular elements of $R$, and
$Q=S^{-1}R$ its total ring of fractions.
If $\mathfrak p_1,\ldots,\mathfrak p_t$ are the minimal
prime ideals of $R$, the standard total quotient ring decomposition (see \cite{AM}) gives
\[
Q\cong\prod_{i=1}^{t}
\operatorname{Frac}(R/\mathfrak p_i).
\]

We first extend the structural description of faithful
finitely generated KM-modules from integral domains
to reduced Noetherian rings.

\begin{theorem}\label{thm:reduced_embedding}
Let $R$ be a reduced Noetherian ring and $M$ a faithful
finitely generated KM-module. Then $M$ is isomorphic
to an ideal of $R$ containing a regular element.
\end{theorem}

\begin{proof}
For every $s\in S$, faithfulness gives
$\operatorname{Ann}_R(sM)=0$.
By Corollary~\ref{cor:annimage}, multiplication by $s$ is injective.
Hence the canonical map $M\to S^{-1}M$ is injective.

Since $R$ is Noetherian, $M$ is finitely presented.
By Theorem~\ref{thm:localization}, $S^{-1}M$ is a KM-module over $Q$.
Moreover, since $M$ is finitely generated,
$\operatorname{Ann}_Q(S^{-1}M)
=S^{-1}\operatorname{Ann}_R(M)=0$.
Each field component of $S^{-1}M$ is nonzero, since otherwise the corresponding nonzero central idempotent would annihilate $S^{-1}M$. Each component is KM by Proposition~\ref{prop:summand}, with the action factoring through its field, and hence has dimension one by Corollary~\ref{thm:field}. Thus $S^{-1}M\cong Q$.

Consequently, $M$ embeds into $Q$.
Clearing denominators on a finite generating set,
we obtain an embedding $M\to R$ whose image is an
ideal $I$ satisfying $S^{-1}I=Q$.
Since $1=i/s$ for some $i\in I$ and $s\in S$, and $R$ embeds in $Q$, we have $i=s$. Thus $I$ contains a regular element.
\end{proof}

The following result characterizes faithful finitely
generated KM-modules in terms of the idempotents of $Q$.

\begin{theorem}\label{thm:reduced_characterization}
Let $R$ be a reduced Noetherian ring and $M$ a faithful
finitely generated $R$-module.
Then $M$ is KM if and only if it is isomorphic to an
ideal $I$ of $R$ containing a regular element and
satisfying
\[
I\cap eQ=(R\cap eQ)I
\]
for every idempotent $e\in Q$.
\end{theorem}

\begin{proof}
First let $I$ be an ideal containing a regular element. Then $S^{-1}I=Q$, and every $f\in\End_R(I)$ localizes to a $Q$-endomorphism of $Q$, hence to multiplication by some $q\in Q$. Since $I\subseteq Q$, $f(x)=qx$ for $x\in I$. As $Q$ is a finite product of fields, $\Ann_Q(q)=eQ$ for an idempotent $e\in Q$. Thus $\Ker f=I\cap eQ$ (including $q=0$, when $e=1$). Also, $r\in R$ annihilates $qI$ if and only if $rq=0$, since $I$ contains a unit of $Q$. Therefore $\Ann_R(\Im f)=R\cap eQ$.

Suppose now that $M$ is KM. By Theorem~\ref{thm:reduced_embedding}, $M\cong I$ for such an ideal. For any idempotent $e\in Q$, write $1-e=a/s$ with $a\in R$ and $s\in S$. Multiplication by $a=s(1-e)$ on $I$ has kernel $I\cap eQ$, since $s$ is a unit in $Q$ and $\Ann_Q(1-e)=eQ$. Its image has annihilator $R\cap eQ$ by the preceding argument. Corollary~\ref{cor:annimage} yields $I\cap eQ=(R\cap eQ)I$.

Conversely, if $M\cong I$ satisfies the stated conditions, every endomorphism $f$ of $I$ has kernel $I\cap eQ=(R\cap eQ)I$ for some idempotent $e\in Q$. Hence $I$, and therefore $M$, is KM.
\end{proof}

\begin{corollary}
If $R$ is an integral domain, the condition in
Theorem~\ref{thm:reduced_characterization} is automatic.
\end{corollary}

\begin{proof}
The only idempotents of the field of fractions of $R$
are $0$ and $1$.
\end{proof}

\begin{corollary}\label{cor:product_domains}
Let $R$ be a finite product of Noetherian integral
domains. A faithful finitely generated $R$-module
is KM if and only if it is isomorphic to an ideal
containing a regular element.
\end{corollary}

\begin{proof}
Every idempotent of $Q$ belongs to $R$.
Hence $I\cap eQ=eI=(R\cap eQ)I$.
Apply Theorem~\ref{thm:reduced_characterization}.
\end{proof}

\begin{corollary}\label{cor:two_minimal_primes}
Let $R$ be a reduced Noetherian ring with exactly
two minimal prime ideals $\mathfrak p_1$ and
$\mathfrak p_2$.
A faithful finitely generated $R$-module is KM
if and only if it is isomorphic to an ideal $I$
containing a regular element and satisfying
\[
I\cap\mathfrak p_i=\mathfrak p_iI,\qquad i=1,2.
\]
\end{corollary}

\begin{proof}
The total ring of fractions of $R$ has exactly two
nontrivial idempotents, whose corresponding ideals
contract to $\mathfrak p_1$ and $\mathfrak p_2$.
Apply Theorem~\ref{thm:reduced_characterization}.
\end{proof}


\begin{example}
Let $R=k[X,Y]/(XY)$, with $x=\overline X$ and $y=\overline Y$. The minimal primes are $(x)$ and $(y)$, and $x+y$ is regular. The principal ideal $(x+y)$ is KM, being cyclic. However, the faithful ideal $I=(x,y)$ is not KM: $I\cap(x)=(x)$, whereas $(x)I=(x^2)\ne(x)$. Apply Corollary~\ref{cor:two_minimal_primes}.
\end{example}

\begin{example}
Let $R=k[X,Y,Z]/(XY)$, with residue classes $x,y,z$, and $I=(z,x+y)$. The element $x+y$ is regular. If $za+(x+y)b\in(x)$, reduction modulo $(x)$ gives $z\bar a+y\bar b=0$ in $k[y,z]$. Thus $\bar a=y\bar c$ and $\bar b=-z\bar c$ for some $\bar c\in k[y,z]$. Lifting $\bar c$ to $c\in R$, we may replace $a,b$ by $a-(x+y)c,b+zc$, respectively, without changing the expression. Both new coefficients belong to $(x)$. Hence $I\cap(x)=(x)I$. By symmetry, $I\cap(y)=(y)I$. Corollary~\ref{cor:two_minimal_primes} shows that $I$ is KM. It is not cyclic at $\mathfrak m=(x,y,z)$, since $z,x+y$ are linearly independent modulo $\mathfrak m^2$ and $\mathfrak m I\subseteq\mathfrak m^2$. Their classes therefore form a basis of $I/\mathfrak m I$ over $k$, so $\dim_k(I_{\mathfrak m}/\mathfrak m I_{\mathfrak m})=2$.
\end{example}

\section{Kernel Multiplication Modules over Artinian Rings}

\begin{proposition}\label{lem:componentKM}
Let $R=R_1\times\cdots\times R_s$ and let
$e_1,\ldots,e_s$ be the corresponding central
idempotents. An $R$-module $M$ is KM if and only
if each $e_iM$ is KM as an $R_i$-module.
\end{proposition}

\begin{proof}
Write $M=\bigoplus_{i=1}^s e_iM$.
Since the action of $R$ on $e_iM$ factors through
$R_i$, the KM property of $e_iM$ over $R$ is
equivalent to its KM property over $R_i$.
Moreover, the annihilators of these summands
are pairwise comaximal.
The assertion follows from  Corollary~\ref{thm:finite-sum}.
\end{proof}
\subsection{Local rings and the socle}

\begin{theorem}\label{thm:local-socle}
Let $(R,\mathfrak m)$ be a local ring and $M$
a finitely generated $R$-module with
$\Soc(M)\ne 0$. Then the following statements
are equivalent:
\begin{enumerate}[label=(\roman*)]
\item $M$ is KM;
\item $M$ is a multiplication module;
\item $M$ is cyclic.
\end{enumerate}
\end{theorem}

\begin{proof}
$(i)\Rightarrow(iii)$ Put $k=R/\mathfrak m$.
Suppose that $\dim_k(M/\mathfrak mM)\geq 2$.
Choose an epimorphism
$\varphi:M/\mathfrak mM\to k$ and a monomorphism
$i:k\to M$, the latter existing since
$\Soc(M)\ne 0$.

Let $\pi:M\to M/\mathfrak mM$ be the canonical
projection and put $f=i\varphi\pi$. The socle contains a simple submodule isomorphic to $k$, which supplies $i$. Since $\pi$ and $\varphi$ are surjective and $i$ is injective, $f\ne0$ and $\Ker f=\pi^{-1}(\Ker\varphi)$. As $\Ker\varphi$ is nonzero and proper, $\mathfrak mM\subsetneq\Ker f\subsetneq M$.
Since $M$ is KM, there exists a proper ideal
$I$ such that $\Ker f=IM$.
As $I\subseteq\mathfrak m$, we obtain
$\Ker f\subseteq\mathfrak mM$, a contradiction.
Hence $\dim_k(M/\mathfrak mM)=1$, and Nakayama's
lemma implies that $M$ is cyclic.

$(iii)\Rightarrow(ii)\Rightarrow(i)$
Follow from Proposition~\ref{prop:mult}.
\end{proof}

\begin{corollary}\label{cor:depthzero}
Let $(R,\mathfrak m)$ be a Noetherian local ring
and $M\ne 0$ a finitely generated KM-module.
If $\operatorname{depth}_R(M)=0$, then $M$
is cyclic.
\end{corollary}

\begin{proof}
Since $\operatorname{depth}_R(M)=0$,
we have $\Soc(M)\ne 0$.
Apply Theorem~\ref{thm:local-socle}.
\end{proof}

\begin{corollary}
Every noncyclic finitely generated KM-module
over a Noetherian local ring has positive depth.
\end{corollary}
\subsection{Artinian rings}

\begin{theorem}\label{thm:artinian}
Let $R$ be an Artinian ring and $M$ a finitely
generated $R$-module. The following statements
are equivalent:
\begin{enumerate}[label=(\roman*)]
\item $M$ is KM;
\item $M$ is a multiplication module;
\item $M$ is cyclic.
\end{enumerate}
\end{theorem}

\begin{proof}
$(i)\Rightarrow(iii)$ Write
$R=R_1\times\cdots\times R_s$, where each $R_i$
is Artinian local, and let
$M=\bigoplus_{i=1}^s e_iM$ be the corresponding
decomposition.

By Proposition~\ref{lem:componentKM}, each $e_iM$ is KM
over $R_i$. Every nonzero $e_iM$ has finite
length, hence nonzero socle.
By Theorem~\ref{thm:local-socle}, each nonzero $e_iM$ is cyclic; the zero components are cyclic as well.
Choose $m_i\in e_iM$ such that $e_iM=R_im_i$.
Then $M=R(m_1+\cdots+m_s)$.

$(iii)\Rightarrow(ii)\Rightarrow(i)$
Follow from Proposition~\ref{prop:mult}.
\end{proof}
\begin{theorem}\label{thm:finite-length}
Let $M$ be an $R$-module of finite length.
Then $M$ is KM if and only if $M$ is cyclic.
\end{theorem}

\begin{proof}
Put $S=R/\Ann_R(M)$. Since $M$ is finitely
generated and faithful over $S$, a finite generating set $m_1,\ldots,m_n$ gives an injective $S$-linear map $S\to M^n$, $s\mapsto(sm_1,\ldots,sm_n)$.
Hence $S$ is Artinian.

The KM property and cyclicity of $M$ are
unchanged when passing from $R$ to $S$.
The assertion follows from Theorem~\ref{thm:artinian}.
\end{proof}
\begin{theorem}\label{thm:finite-length-rickart}
Let $M$ be a nonzero $R$-module of finite length.
The following statements are equivalent:
\begin{enumerate}[label=(\roman*)]
\item $M$ is KM and Rickart;
\item $M$ is cyclic and semisimple;
\item $M$ is a finite direct sum of pairwise
nonisomorphic simple modules.
\end{enumerate}
\end{theorem}

\begin{proof}
$(i)\Rightarrow(ii)$ By Theorem~\ref{thm:finite-length},
$M$ is cyclic. Put $S=R/\Ann_R(M)$.
Then $M\cong S$ as an $S$-module, and $S$ is
an Artinian ring.

Since $M$ is Rickart, $S$ is a Rickart
$S$-module. In particular, $S$ is reduced: if $a^2=0$, then $\Ann_S(a)=eS$ for an idempotent $e$. Since $a\in eS$, we have $ea=a$; since $e\in\Ann_S(a)$, we have $ea=0$. Thus $a=0$.
Being Artinian and reduced, $S$ is a finite
product of fields by the standard Artinian ring structure theorem \cite{AM}. Thus $M$ is semisimple.

$(ii)\Rightarrow(iii)$ A cyclic semisimple
module over a commutative ring is a finite
direct sum of pairwise nonisomorphic simple
modules.

$(iii)\Rightarrow(i)$ The KM property follows
from Corollary~\ref{thm:finite-sum}, while the Rickart
property follows from semisimplicity.
\end{proof}
\begin{example}
Let $R=k[X,Y]_{(X,Y)}$, where $k$ is a field,
and let $M=(X,Y)R$.
Since $M$ is torsion-free of rank one,
it is KM and Rickart by Proposition~\ref{prop:rankone}.
However, $M$ is not cyclic, since
$\dim_k(M/M^2)=2$.
Moreover, $\Soc(M)=0$.
\end{example}

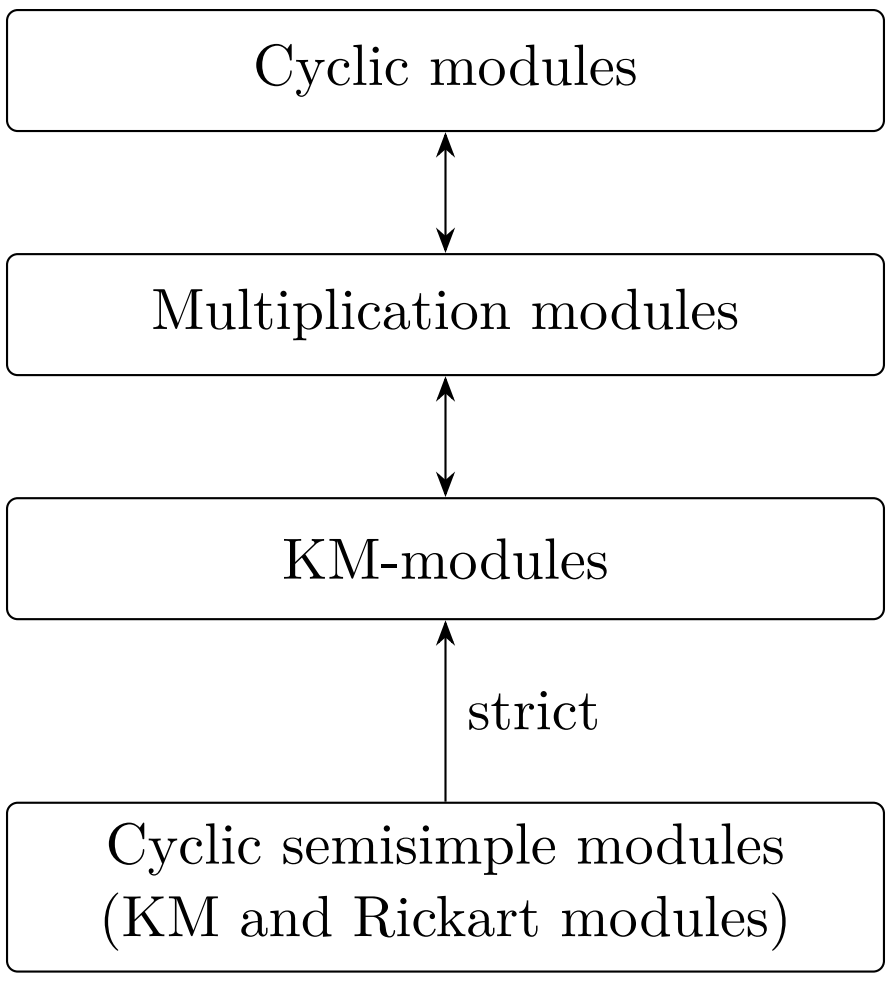
\begin{figure}[htbp]
\centering

\begin{tikzpicture}[
    node distance=0.8cm,
    every node/.style={font=\small},
    module/.style={
        draw,
        rounded corners=2pt,
        minimum width=5.8cm,
        minimum height=0.8cm,
        align=center
    },
    >=Stealth
]

\node[module] (C) {Cyclic modules};
\node[module,below=of C] (Mult)
    {Multiplication modules};
\node[module,below=of Mult] (KM)
    {KM-modules};
\node[module,below=1.2cm of KM] (KR)
    {Cyclic semisimple modules\\
     (KM and Rickart modules)};

\draw[<->] (C) -- (Mult);
\draw[<->] (Mult) -- (KM);
\draw[->] (KR) -- node[right]{strict} (KM);

\end{tikzpicture}
\caption{Relationships between classes of modules
of finite length.}
\label{fig:finite-length}
\end{figure}

The relationships between the above classes of
modules of finite length are summarized in
Figure~\ref{fig:finite-length}.
The strict implication follows from
Example~\ref{ex:Z4}.

\section{Closure Properties and Hereditary KM-Modules}
\begin{proposition}\label{prop:extension}
The class of KM-modules is not closed under submodules, quotients or extensions.
\end{proposition}
\begin{proof}
Let $R=k[X,Y]/(X,Y)^2$, where $k$ is a field. The regular module $R$ is KM, but its maximal ideal is isomorphic to $k\oplus k$ and is not KM by Corollary~\ref{cor:semisimple}.

The KM $\mathbb Z$-module $\mathbb Q$ has quotient $\mathbb Q/\mathbb Z$, whose only ideal multiples are zero and itself, since every nonzero ideal is $n\mathbb Z$ for some $n\geq1$ and $n(\mathbb Q/\mathbb Z)=\mathbb Q/\mathbb Z$. For a prime $p$, the endomorphism $q+\mathbb Z\mapsto pq+\mathbb Z$ has kernel $(\frac1p\mathbb Z)/\mathbb Z$, a nonzero proper subgroup. Hence this quotient is not KM.

Finally, the split exact sequence $0\to k\to k^2\to k\to0$ shows failure of closure under extensions by Corollary~\ref{thm:field}.
\end{proof}
\begin{example}
The converse of Theorem~\ref{thm:semicommutative} fails even for finite-length modules. Let $R=k[X,Y]/(X,Y)^2$ and $M=\Hom_k(R,k)$ with its natural $R$-action. Finite-dimensional duality gives $\End_R(M)\cong\End_R(R)^{\mathrm{op}}\cong R$. However, $\dim_k(M/\mathfrak mM)=\dim_k\Soc(R)=2$, where $\mathfrak m=(\overline X,\overline Y)$. Thus $M$ is not cyclic and is not KM by Theorem~\ref{thm:artinian}.
\end{example}
\begin{definition}
A module is hereditary KM (HKM) if every submodule is KM.
\end{definition}
\begin{proposition}
Every torsion-free rank-one module over a domain is HKM.
\end{proposition}
\begin{proof}
Every nonzero submodule is torsion-free of rank one. Apply Proposition~\ref{prop:rankone}.
\end{proof}
\begin{theorem}\label{thm:hereditary-artinian}
A finite-length module is HKM if and only if every submodule is cyclic.
\end{theorem}
\begin{proof}
Apply Theorem~\ref{thm:finite-length} to each submodule.
\end{proof}
\begin{corollary}\label{cor:HKM-uniserial}
A finitely generated module over an Artinian local ring is HKM if and only if it is uniserial.
\end{corollary}
\begin{proof}
If $M$ is HKM and $A,B\leq M$, then $A+B$ is cyclic by Theorem~\ref{thm:hereditary-artinian}. If both $A$ and $B$ were proper in $A+B$, they would lie in its unique maximal submodule, a contradiction. Thus they are comparable. Conversely, every nonzero submodule of a uniserial finite-length module has a unique maximal submodule and is cyclic by Nakayama's lemma. Apply Theorem~\ref{thm:hereditary-artinian}.
\end{proof}
\begin{corollary}
An Artinian local ring is a chain ring if and only if its regular module is HKM.
\end{corollary}

\section{Further Questions}
\begin{enumerate}[label=\textbf{Problem \arabic*.},leftmargin=*]
\item Under what conditions does the KM property pass to localizations without finite presentation? Theorem~\ref{thm:localization} does not settle this case.
\item Characterize finitely generated KM-modules
over reduced Noetherian rings without the
faithfulness assumption.
\item Study modules whose endomorphism images are ideal multiples of the module and their relation to KM and dual Rickart modules.
\end{enumerate}

\section*{Conflict of Interest}
The authors declare no conflict of interest.

\section*{Data Availability Statement}
Data sharing is not applicable to this article as no new data were created or analyzed in this study.

\end{document}